\documentclass[11pt,a4paper,reqno]{amsart}
\usepackage[T1]{fontenc}
\usepackage{lmodern,amsmath,amssymb,amsthm,mathtools,microtype,needspace,mathrsfs}
\usepackage[hmargin=28mm,vmargin=24mm]{geometry}
\usepackage[hidelinks]{hyperref}
\newtheorem{theorem}{Theorem}[section]
\newtheorem{lemma}[theorem]{Lemma}
\newtheorem{proposition}[theorem]{Proposition}
\newtheorem{corollary}[theorem]{Corollary}
\theoremstyle{definition}
\newtheorem{definition}[theorem]{Definition}
\theoremstyle{remark}
\newtheorem{remark}[theorem]{Remark}
\numberwithin{equation}{section}
\newcommand{\R}{\mathbb R}
\newcommand{\Z}{\mathbb Z}
\newcommand{\Cat}{\operatorname{Cat}}
\newcommand{\Shi}{\operatorname{Shi}}
\newcommand{\Id}{\mathrm{Id}}
\newcommand{\EE}{\mathscr E}
\newcommand{\LL}{\mathcal L}
\DeclareMathOperator{\Quot}{Quot}
\newcommand{\MM}{\mathcal M}
\newcommand{\HH}{\mathcal H}
\newcommand{\Der}{\operatorname{Der}}
\newcommand{\ip}[2]{\langle #1,#2\rangle}
\allowdisplaybreaks[1]
\title[Operator formulas for Catalan and Shi bases]{Uniform operator formulas for bases of extended Catalan and Shi arrangements}
\author{Daisuke Suyama}
\thanks{Department of Electronics and Information Engineering, Hokkai-Gakuen University, Hokkaido 062-8605, Japan. E-mail: \texttt{dsuyama@hgu.jp}.}
\hypersetup{pdfauthor={Daisuke Suyama},pdftitle={Uniform operator formulas for bases of extended Catalan and Shi arrangements}}
\date{}
\begin{document}
\begin{abstract}
Let $\Phi$ be a reduced irreducible crystallographic root system. We construct a difference analogue of the Euler operator that preserves Weyl group invariant logarithmic derivations of the extended Catalan arrangement. A polynomial realization and a finite spectral projection lift Terao's homogeneous basis of the corresponding Coxeter multiarrangement to an explicit basis of the Catalan cone. The existence of a lift follows from known freeness and Ziegler restriction. From the Catalan element of least degree, we construct an initial Shi derivation by a corrected affine reflection associated with the highest root. Corrected simple reflections then give both simple-root bases of the extended Shi arrangement for every type. This gives a uniform operator formula for the explicit basis problem of Abe and Terao.
\end{abstract}
\maketitle

\section{Introduction}\label{sec:introduction}
Let $V$ be an $\ell$-dimensional Euclidean space and $\Phi$ a reduced irreducible crystallographic root system in $V$. Normalize the inner product so that each long root has squared length $2$. Let $S=S(V^*)$ be the symmetric algebra of the dual space $V^*$ over $\R$, identified with the algebra of polynomial functions on $V$. Choose orthonormal coordinates $x_1,\ldots,x_\ell$ and write $x=(x_1,\ldots,x_\ell)^{\mathsf T}$. For $u\in V$ we identify $u$ with the linear form $u(x)=\ip{u}{x}$.

Fix a positive system $\Phi^+$ and let $W$ be the Weyl group of $\Phi$. For $\alpha\in\Phi^+$ and $j\in\Z$, put $H_{\alpha,j}=\{x\in V\mid\alpha(x)=j\}$. The extended Catalan and Shi arrangements are
\begin{align*}
 \Cat^m(\Phi)&=\{H_{\alpha,j}\mid\alpha\in\Phi^+,\ -m\leq j\leq m\},&&m\in\Z_{\geq0},\\
 \Shi^m(\Phi)&=\{H_{\alpha,j}\mid\alpha\in\Phi^+,\ 1-m\leq j\leq m\},&&m\in\Z_{>0}.
\end{align*}
We work with their cones in $V\oplus\R$, obtained by homogenizing each affine equation with a variable $z$ and adjoining the hyperplane $z=0$. For example, the defining polynomial of the Catalan cone in $R=S[z]$ is
\begin{equation}\label{eq:def}
 Q(\mathbf c\Cat^m(\Phi))=z\prod_{\alpha\in\Phi^+}\prod_{j=-m}^{m}(\alpha(x)-jz).
\end{equation}

For a central arrangement $\mathcal A$, let $D(\mathcal A)$ be the module of polynomial derivations $\theta$ for which $\theta(\lambda)$ is divisible by $\lambda$ for every defining linear form $\lambda$. The arrangement is free if this module is free over the polynomial ring. The degree of a homogeneous derivation is the common degree of its nonzero coefficient polynomials; the degrees of a homogeneous basis of a free arrangement are its exponents. For a central arrangement $\mathcal C$ in $V\oplus\R$ containing $z=0$, put
\[
 D_0(\mathcal C)=\{\theta\in D(\mathcal C)\mid\theta(z)=0\},\qquad
 \theta_E=z\partial_z+\sum_{j=1}^{\ell}x_j\partial_{x_j}.
\]
Since $\theta(z)/z\in R$ for $\theta\in D(\mathcal C)$, subtracting $(\theta(z)/z)\theta_E$ gives
\begin{equation}\label{eq:decomposition}
 D(\mathcal C)=R\theta_E\oplus D_0(\mathcal C).
\end{equation}
It therefore suffices to construct bases for $D_0$.

Let $h$ and $1=e_1\leq\cdots\leq e_\ell$ be the Coxeter number and the exponents of $\Phi$. Yoshinaga \cite{Yoshinaga} proved that the Catalan and Shi cones are free with exponents $(1,mh+e_1,\ldots,mh+e_\ell)$ and $(1,mh,\ldots,mh)$, respectively, using Terao's result on Coxeter multiarrangements \cite{Terao}.

Abe, Enomoto, Feigin and Yoshinaga \cite[\S5]{AEFY} gave a uniform construction of bases for the extended Catalan cones using non-homogeneous quasi-invariants. Using the associated graded description of Etingof and Rains \cite{ER}, they choose lifts of homogeneous logarithmic derivations and homogenize the lifts to obtain a basis. We give a finite operator formula that computes a distinguished lift of each prescribed homogeneous $W$-invariant logarithmic derivation of multiplicity $2m+1$. Applied to Terao's basis, it gives the Catalan basis in Theorem~\ref{thm:main}. Our second formula starts from its least-degree element: a corrected reflection associated with the highest root, followed by corrected simple reflections, gives both simple-root bases of the extended Shi arrangement (Theorem~\ref{thm:shi} and Proposition~\ref{prop:srb}). Both formulas are outlined in \hyperref[subsec:outline]{The general constructions} below.

Abe and Suyama \cite{AS} constructed explicit bases for the extended Catalan and Shi arrangements of type $A_2$. Suyama and Yoshinaga \cite{SY} gave a construction for type $A$ using discrete integrals; see also the Bernoulli-polynomial construction of Gao and Si \cite{GS}. Feigin, Wang and Yoshinaga \cite{FWY} proposed a formula for the extended Catalan arrangement of type $B_2$. Kawanoue \cite{Kawanoue} proved their conjecture and extended the construction to type $B_\ell$. Guo, Wang and Wang \cite{GWW} obtained a basis in type $D_\ell$. For the Shi arrangement with $m=1$, explicit bases have been constructed in the classical types using Bernoulli polynomials and their variants \cite{ST,SuyamaBC,GPT}.

There is a natural way to relate the two basis problems to homogeneous ones. If $\theta\in D_0(\mathbf c\Cat^m(\Phi))$, then
\[
 \theta(\alpha(x))\in\left(\prod_{j=-m}^{m}(\alpha(x)-jz)\right)R
 \qquad(\alpha\in\Phi^+).
\]
Setting $z=0$ gives the condition of the Coxeter multiarrangement with constant multiplicity $2m+1$. Similarly, the Shi cone restricts to the Coxeter multiarrangement with multiplicity $2m$. We shall first lift a known homogeneous basis for multiplicity $2m+1$ to the Catalan cone, then construct a Shi basis from the Catalan element of least degree. The following rank-one calculation illustrates both steps.

\subsection*{The motivating example: type \texorpdfstring{$A_1$}{A1}}
Consider $\Phi=A_1=\{\alpha,-\alpha\}$ and $m=1$, with root coordinate $t=\alpha(x)$. For the Coxeter multiarrangement with multiplicity $3$, the derivation $t^3\partial_t$ is a basis. For the Catalan cone the required coefficient must be divisible by $t(t-z)(t+z)$. Thus in the affine chart $z=1$ we would like to lift the homogeneous polynomial $t^3$ to $t^3-t$.

The ordinary Euler operator $t\partial_t$ acts on a monomial of degree $r$ by multiplication by $r$. Consider its difference analogue
\begin{equation}\label{eq:a1-L}
 Lf(t)=\frac{t-1}{4}\bigl(f(t+2)-f(t)\bigr)
       -\frac{t+1}{4}\bigl(f(t-2)-f(t)\bigr).
\end{equation}
Translation by $\pm\alpha$ changes the root coordinate by $\pm2$, since $\ip{\alpha}{\alpha}=2$. The operator preserves odd polynomials. Moreover, if an odd polynomial vanishes at $t=\pm1$, so does its image under $L$: at $t=1$ the first coefficient is zero and the remaining difference only uses $t=1,-1$. Thus $L$ preserves the odd polynomials satisfying the Catalan divisibility condition.

On the other hand, $L$ is defined even on polynomials that do not satisfy this condition. Direct calculation gives
\[
 L(t)=t,\qquad L(t^3)=3t^3-2t.
\]
In particular, $L$ retains the action of the Euler operator on the highest homogeneous part. To remove the unwanted contribution of the degree-one eigenspace, apply the normalized factor $(L-\Id)/2$. This yields
\begin{equation}\label{eq:a1-lift}
 g(t)=\frac{L-\Id}{2}(t^3)=t^3-t,
 \qquad Lg=3g.
\end{equation}
The desired lift is therefore the degree-three eigenpolynomial of $L$ with highest part $t^3$. Homogenizing it gives the coefficient $U(t,z)=t(t^2-z^2)$ of the Catalan derivation.

We can also pass directly from $U$ to a Shi derivation. The reflection in the affine hyperplane $t=z$ sends $t$ to $2z-t$. Because $U$ is odd in $t$, its induced action on the coefficient vector sends $U(t,z)$ to $U(t-2z,z)$. The difference of these two polynomials is divisible by $z$. After division by $z$, this difference is still divisible by $t-z$, but it need not vanish at $t=0$. Replacing one factor $t-z$ by $t$ gives the corrected difference
\begin{equation}\label{eq:a1-shi}
 \frac{t}{t-z}\frac{U(t,z)-U(t-2z,z)}{z}=6t(t-z).
\end{equation}
Indeed, $U(t,z)-U(t-2z,z)=6z(t-z)^2$. The resulting polynomial is a nonzero constant multiple of the coefficient of a basis derivation for $D_0(\mathbf c\Shi^1(A_1))$. The two operations in \eqref{eq:a1-lift} and \eqref{eq:a1-shi} are the rank-one versions of the constructions developed in this paper. Poles can occur even in rank one, as the case $m=2$ in Section~\ref{subsec:polynomial} illustrates. In higher rank we must also pass from the highest root to all simple roots.

\subsection*{The general constructions}\label{subsec:outline}
The Euler operator on $S$ is $E=\sum_{j=1}^{\ell}x_j\partial_{x_j}$. If $f$ is homogeneous of degree $r$, then $Ef=rf$. We construct a difference operator $\EE_m$ with the same action on highest homogeneous parts, preserving the $W$-invariant logarithmic derivations of the affine Catalan arrangement. Difference operators with degree-related eigenvalues also occur in interpolation theory \cite{Knop}. For the role of shift operators in the associated graded description of quasi-invariants, see \cite[Remark 6.7]{ER}.

More precisely, let $F_i$ be the coefficient vectors of Terao's homogeneous basis \eqref{eq:terao} for multiplicity $2m+1$, of degrees $d_i=mh+e_i$. We introduce a polynomial realization $\LL_m$ of $\EE_m$ in \eqref{eq:L}, so that it can act on these homogeneous inputs without introducing rational functions. Generalizing \eqref{eq:a1-lift}, we obtain the Catalan basis by homogenizing
\[
 G_i=\prod_{k=1}^{\lfloor d_i/2\rfloor}
       \frac{\LL_m-(d_i-2k)\Id}{2k}\,F_i.
\]
The spectral projection is standard linear algebra; as for quasi-invariant Hermite polynomials \cite{FHV}, the eigenvalue equation selects the lower-degree terms. Remark~\ref{rem:macdonald} identifies the shift coefficients in terms of the quasi-minuscule Macdonald operator. The polynomial realization allows us to apply the finite product directly to each prescribed homogeneous input $F_i$, even when $F_i$ fails the translated logarithmic conditions. The resulting $G_i$ does not depend on the auxiliary regular vector used to define $\LL_m$.

For Shi arrangements, Abe and Terao \cite{AT} introduced two distinguished bases, the simple-root bases (SRB$+$ and SRB$-$), and characterized them by divisibility conditions. Their preprint \cite[Problem 3.4]{AT} asks for explicit constructions of both simple-root bases for every irreducible root system and every positive extension parameter (arXiv:1111.3510v2). It also records the case $m=1$ in type $G_2$. Related work on deformations and free subarrangements includes \cite{GGC,JG}. Wang \cite{WangB} constructed the type-$B_\ell$ simple-root bases from Kawanoue's least-degree Catalan element by translation and simple reflections. The finite reflection step is already implicit in \cite{AT,WangB}; see Remark~\ref{rem:reflection-comparison}.

Our additional ingredient generalizes \eqref{eq:a1-shi} to any type. If $\beta$ is the highest root and $U(x,z)=z^{mh+1}G_1(x/z)$, we construct an initial Shi coefficient vector by
\[
 B_0(x,z)=\frac{\beta(x)+(m-1)z}{\beta(x)-z}
 \frac{U(x,z)-U(x-z\beta,z)}{z}.
\]
Its restriction at $z=0$ is the directional derivative of $F_1$ along $\beta$. Corrected simple reflections along the Dynkin diagram change this direction to each simple root in turn, giving both simple-root bases, even for $E_8$, $F_4$ and $G_2$, which have no nonzero minuscule coweight. The Shi construction uses the Catalan basis and proves the basis property by restriction, without assuming freeness of the Shi cone.

Section~\ref{sec:euler} develops the elementary spectral projection used throughout. Section~\ref{sec:difference} defines the difference operator, proves preservation of the logarithmic conditions and constructs its polynomial realization. In Section~\ref{sec:catalan} we combine this operator with Ziegler restriction to obtain the Catalan basis. Section~\ref{sec:shi} constructs the Shi bases from the least-degree Catalan element.

\Needspace{10\baselineskip}
\section{Euler-type operators}\label{sec:euler}
For $r\geq0$, let $S_r$ be the space of homogeneous polynomials of degree $r$, and put $S_r=0$ for $r<0$. A polynomial has parity $(-1)^r$ if $f(-x)=(-1)^rf(x)$. Write $[f]_r$ for its homogeneous part of degree $r$.

\begin{definition}\label{def:euler-type}
A real linear operator $\mathcal E:S\to S$ is called an Euler-type operator in this paper if, for every $f\in S_r$,
\begin{equation}\label{eq:euler-type}
 \mathcal E f-rf\in\bigoplus_{k\geq1} S_{r-2k}.
\end{equation}
\end{definition}
Such an operator does not increase degree and preserves parity. We use the same notation for its componentwise action on polynomial vectors.

As in the rank-one example, suppose we are given $f\in S_r$ and wish to find a polynomial $g=f+g_{r-2}+g_{r-4}+\cdots$, with $g_j\in S_j$, satisfying $\mathcal Eg=rg$. On the space of polynomials of parity $(-1)^r$ and degree at most $r$, the operator $\mathcal E$ is triangular with possible eigenvalues $r,r-2,\ldots$. To select the eigenvalue $r$, we take a polynomial which equals $1$ at $r$ and vanishes at the other possible eigenvalues. For $r\geq0$ put
\begin{equation}\label{eq:pi}
 \pi_r(X)=\prod_{k=1}^{\lfloor r/2\rfloor}\frac{X-(r-2k)}{2k},
\end{equation}
with the empty product equal to $1$.

\begin{proposition}\label{prop:projection}
Let $\mathcal E$ be an Euler-type operator. Suppose that $f$ has parity $(-1)^r$ and degree at most $r$. Then
\begin{align}
 [\pi_r(\mathcal E)f]_r&=[f]_r,\label{eq:top-proj}\\
 \pi_r(\mathcal E)f&=0\quad\text{if }\deg f\leq r-2,\label{eq:zero-proj}\\
 (\mathcal E-r\Id)\pi_r(\mathcal E)f&=0.\label{eq:eigen-proj}
\end{align}
In particular, for $f\in S_r$, the polynomial $g=\pi_r(\mathcal E)f$ is the unique polynomial of degree at most $r$ with $[g]_r=f$ satisfying $\mathcal Eg=rg$.
\end{proposition}
\begin{proof}
Each normalized factor of \eqref{eq:pi} preserves the homogeneous component of degree $r$, by \eqref{eq:euler-type}. This proves \eqref{eq:top-proj}.

Suppose now that $f$ has degree at most $r-2$. Apply the commuting factors in the order $k=1,2,\ldots,\lfloor r/2\rfloor$. The first factor cancels the component of degree $r-2$; since parity is preserved, its image has degree at most $r-4$. Repeating the argument cancels successively all remaining components. This proves \eqref{eq:zero-proj}.

The polynomial $(\mathcal E-r\Id)f$ has degree at most $r-2$ and parity $(-1)^r$. Applying \eqref{eq:zero-proj} to it and using commutativity gives \eqref{eq:eigen-proj}. Finally, if two eigenvectors with eigenvalue $r$ had the same highest component, their nonzero difference would have some degree $q<r$. Comparing its degree $q$ components on both sides of the eigenvalue equation would give $q=r$, a contradiction.
\end{proof}

Let $M\subseteq S^\ell$ be a real linear subspace preserved by $\mathcal E$. If a homogeneous vector $F$ of degree $r$ is the highest homogeneous part of $K\in M$ with parity $(-1)^r$, then Proposition~\ref{prop:projection} gives
\begin{equation}\label{eq:general-lift}
 \pi_r(\mathcal E)F=\pi_r(\mathcal E)K\in M.
\end{equation}
We do not need to compute $K$. Only its existence is required. This observation is essential below, since a homogeneous logarithmic vector need not itself satisfy the translated logarithmic conditions.

\section{A difference Euler operator associated with a root system}\label{sec:difference}
Let $\mathcal A_\Phi=\Cat^0(\Phi)$ be the Coxeter arrangement. Using the positive roots as defining forms, write
\[
 Q_\Phi(x):=Q(\mathcal A_\Phi)(x)=\prod_{\alpha\in\Phi^+}\alpha(x).
\]
Let $n=|\Phi^+|$, let $\Omega=\{\tau\in\Phi:\ip{\tau}{\tau}=2\}$ be the set of long roots, and put $\kappa=|\Omega|/\ell$.
Recall that $2n=\ell h$ and $\sum_i e_i=n$. For $y\in V$ and $\alpha\in\Phi$, $\tau\in\Omega$, we have
\begin{equation}\label{eq:roots}
 \sum_{\tau\in\Omega}\ip{\tau}{y}\tau=2\kappa y,\qquad
 \ip{\alpha}{\tau}\in\{0,\pm1,\pm2\}.
\end{equation}
Indeed, the symmetric endomorphism in the first identity commutes with $W$, which is irreducible on $V$, and its trace is $2|\Omega|$. The second follows from crystallographic integrality, $\ip{\tau}{\tau}=2$, and the Cauchy--Schwarz inequality; equality $|\ip{\alpha}{\tau}|=2$ occurs precisely for $\alpha=\pm\tau$. In particular, these assertions hold also for non-simply-laced root systems.

Identify $V$ with $\R^\ell$ in our orthonormal coordinates. For a polynomial vector $F=(f_1,\ldots,f_\ell)^{\mathsf T}$ in $S^\ell$ or $R^\ell$, put $\theta_F=\sum_{j=1}^{\ell}f_j\partial_{x_j}$. In the latter case $\theta_F(z)=0$. For $u\in V$ we write $u(F)=\ip{u}{F}$, so that $\theta_F(\alpha(x)-jz)=\alpha(F)$ when $F\in R^\ell$. For a polynomial $p$, denote its column gradient by $\nabla p$ and its directional derivative by $\partial_u p=\ip{u}{\nabla p}$. The same directional derivative notation is used componentwise on vectors.

\subsection{The rational difference operator}
We seek a difference operator using translations by the long roots. These directions have two useful properties. The first identity in \eqref{eq:roots} gives the ordinary Euler operator after summing the directional derivatives with coefficients $\tau(x)$. The second identity ensures that a translation can change a root coordinate only by $0$, $\pm1$ or $\pm2$. To preserve the Catalan conditions, the coefficient of a translation must vanish when it would move a point on a boundary hyperplane to a root coordinate outside the permitted interval. The factors in the following formula provide these zeros; their denominators ensure that the leading term of the coefficient is $\tau(x)$.

For $m\in\Z_{\geq0}$ and $\tau\in\Omega$ set
\begin{equation}\label{eq:b}
 b_{m,\tau}(x)=\frac{(\tau(x)-m)(\tau(x)+1-m)}{\tau(x)}
 \prod_{\substack{\gamma\in\Phi\\\ip{\gamma}{\tau}=1}}
       \frac{\gamma(x)-m}{\gamma(x)}.
\end{equation}
Define the rational difference operator
\begin{equation}\label{eq:E}
 \EE_m f(x)=\frac1{2\kappa}\sum_{\tau\in\Omega}b_{m,\tau}(x)
 \bigl(f(x+\tau)-f(x)\bigr).
\end{equation}
\begin{remark}\label{rem:macdonald}
Let $a^{\mathrm{rat}}_{m,\tau}$ denote the limit of the quasi-minuscule Macdonald coefficient in \cite[(2.2)--(2.3)]{Chalykh} as $q\to1$ with $t_\alpha=q^{-m}$ for all roots. A factor indexed by $\gamma$ with $\ip{\gamma}{\tau}>0$ tends to $(\gamma(x)-m)/\gamma(x)$. The extra factor for $\ip{\gamma}{\tau}=2$ occurs only for $\gamma=\tau$ and tends to $(\tau(x)+1-m)/(\tau(x)+1)$. Comparing with \eqref{eq:b} gives
\[
 b_{m,\tau}(x)=(\tau(x)+1)a^{\mathrm{rat}}_{m,\tau}(x).
\]
This factor has an operator interpretation. Put $p(x)=\ip{x}{x}/2$, let $M_p$ denote multiplication by $p$, and write $T_\tau f(x)=f(x+\tau)$. For $D_{\rm rat}=\sum_{\tau\in\Omega}a^{\mathrm{rat}}_{m,\tau}(T_\tau-\Id)$, the commutator $C=D_{\rm rat}M_p-M_pD_{\rm rat}$ has shift coefficient $a^{\mathrm{rat}}_{m,\tau}(x)(p(x+\tau)-p(x))=b_{m,\tau}(x)$, since $\ip{\tau}{\tau}=2$. Thus $2\kappa\EE_m f=Cf-(C1)f$, with the last term accounting for the subtraction in \eqref{eq:E}.
\end{remark}
Since $\Omega$ is $W$-stable, the coefficients satisfy
\begin{equation}\label{eq:cov-b}
 b_{m,w\tau}(wx)=b_{m,\tau}(x)\qquad(w\in W).
\end{equation}
In particular $\EE_m$ is $W$-equivariant.

The name difference Euler operator is justified by the limit in which every shift $\tau$ is replaced by $\varepsilon\tau$, the offsets $m$ and $1-m$ in the affine factors are scaled by $\varepsilon$, and differences are divided by $\varepsilon$. Away from $Q_\Phi=0$, as $\varepsilon\to0$ the coefficient tends to $\tau(x)$ and the difference quotient to $\partial_\tau f$; thus the limit is $Ef$ by \eqref{eq:roots}. The rational coefficients can, however, introduce poles.

Put $C_{m,\tau}=Q_\Phi b_{m,\tau}$. Pairing opposite roots in \eqref{eq:b} and using \eqref{eq:roots} gives the polynomial formula
\begin{equation}\label{eq:C}
 C_{m,\tau}(x)=(\tau(x)+1-m)
 \prod_{\alpha\in\Phi^+}
 \bigl(\alpha(x)-m\operatorname{sgn}\ip{\alpha}{\tau}\bigr),
\end{equation}
where $\operatorname{sgn}(0)=0$. In particular all denominators in \eqref{eq:E} divide $Q_\Phi$.

\subsection{Preservation of the logarithmic conditions}
Put $p_m(t)=\prod_{j=-m}^{m}(t-j)$. Let $\MM_m$ be the real vector space of polynomial vectors satisfying
\begin{align*}
 F(wx)&=wF(x) &&(w\in W),\\
 \alpha(F)&\in p_m(\alpha(x))S &&(\alpha\in\Phi^+).
\end{align*}
The second condition states tangency to all the hyperplanes of the affine Catalan arrangement. We use the first condition to cancel the possible poles of \eqref{eq:E}.
\begin{lemma}\label{lem:preserve}
The rational difference operator $\EE_m$ maps $\MM_m$ into $\MM_m$.
\end{lemma}
\begin{proof}
Fix $F\in\MM_m$. Equivariance of $\EE_mF$ as a rational vector follows from \eqref{eq:cov-b}. We verify polynomiality and tangency.

\smallskip
\noindent\emph{(1) Polynomiality.} The denominator divides $Q_\Phi$ by \eqref{eq:C}. Fix $\alpha\in\Phi^+$, put $t=\alpha(x)$ and $s=s_\alpha$, the orthogonal reflection in $t=0$. We check that the possible residue along $t=0$ vanishes, working away from the other root hyperplanes.

For a tangential vector $u\in H_{\alpha,0}$, let $g=u(F)$. Equivariance implies $g(sx)=g(x)$. When $sx=x$, the difference $g(x+s\tau)-g(x)$ equals $g(x+\tau)-g(x)$. On the other hand, \eqref{eq:cov-b} implies
\[
 \alpha(x)b_{m,s\tau}(x)=-\alpha(sx)b_{m,\tau}(sx).
\]
On $t=0$, the restrictions of $tb_{m,s\tau}$ and $tb_{m,\tau}$ are negatives of each other. Consequently the residues of the summands for $\tau$ and $s\tau$ cancel. If $s\tau=\tau$, then $\ip{\alpha}{\tau}=0$ and there is no pole. This proves cancellation in each tangential component.

For the normal component $f=\alpha(F)$, write $k=\ip{\alpha}{\tau}$. If $k=0$ there is no pole. If $m\geq1$ and $0<|k|\leq m$, then $f(x)=f(x+\tau)=0$ on $t=0$, since the two root coordinates are $0$ and $k$, both in $[-m,m]$. Thus the difference cancels the possible pole term by term. The remaining case is $m=1$ and $|k|=2$, in which $\tau=\pm\alpha$. The coefficient in \eqref{eq:b} then has no pole along $t=0$, because its leading rational factor reduces to $\tau(x)-1$. For $m=0$ all coefficients in \eqref{eq:b} are polynomial. This proves cancellation in the normal component as well.

Every factor of $Q_\Phi$ occurs only once. Since the residue cancels along each of its distinct linear factors, $\EE_mF$ is polynomial.

\smallskip
\noindent\emph{(2) Translated hyperplanes.} Equivariance gives $\alpha(\EE_m F)=0$ on $H_{\alpha,0}$, and reduces the negative translates to the positive ones. Let $1\leq j\leq m$ and work on a general point of $H_{\alpha,j}$ away from $Q_\Phi=0$. Write $f=\alpha(F)$ and $k=\ip{\alpha}{\tau}$ as before. Here $f(x)=0$. The shifted coordinate is $\alpha(x+\tau)=j+k$. If $-m\leq j+k\leq m$, then $f(x+\tau)=0$ as well. Otherwise, by \eqref{eq:roots}, necessarily either $k=1$ and $j=m$, or $k=2$ and $j\in\{m-1,m\}$ with $j\geq1$. In the first case $b_{m,\tau}$ contains the zero factor $(\alpha(x)-m)/\alpha(x)$. In the second case $\tau=\alpha$ and its factor $(\alpha(x)-m)(\alpha(x)+1-m)/\alpha(x)$ vanishes. Every summand of $\EE_m f$ is therefore zero there. Since $\EE_m f$ is polynomial, it vanishes on all of $H_{\alpha,j}$. Equivariance and the central condition give divisibility by $p_m(\alpha(x))$. Thus $\EE_mF\in\MM_m$.
\end{proof}

\subsection{A polynomial realization}\label{subsec:polynomial}
Lemma~\ref{lem:preserve} gives a polynomial output on $\MM_m$. Our starting vectors $F_i$, however, satisfy the homogeneous condition $\alpha(x)^{2m+1}\mid\alpha(F_i)$. This need not give the zeros on translated hyperplanes used in the proof of the lemma.

The distinction already appears in type $A_1$. Keep the coordinate $t$ of the introduction and take $m=2$. The homogeneous input is now $f(t)=t^5$. In \eqref{eq:b} the two coefficients are $t-3+2/t$ and $-t-3-2/t$. The singular terms in \eqref{eq:E} therefore contribute
\[
 \frac{1}{2t}\bigl(f(t+2)-f(t-2)\bigr).
\]
At $t=0$ the difference in parentheses is $64$, so $\EE_2(t^5)$ has a pole with residue $32$. For a Catalan input the zeros at $t=2,-2$ cancel this pole. The introductory example with $m=1$ required no cancellation because its coefficients were already polynomial.

To iterate the operator on homogeneous inputs, we now extract a polynomial from each output while keeping every output that is already polynomial. All possible denominators divide $Q_\Phi$, so it suffices to define this extraction on fractions $f/Q_\Phi$. Polynomial division along a regular direction does this and respects degrees.

Fix $v\in V$ with $Q_\Phi(v)\ne0$. For $f\in S$, regard $f(x+tv)$ and $Q_\Phi(x+tv)$ as polynomials in $t$ with coefficients in $S$. Divide the first by the second:
\[
 f(x+tv)=Q_\Phi(x+tv)\,q(x,t)+r(x,t),\qquad \deg_t r<\deg Q_\Phi.
\]
The divisor has leading coefficient $Q_\Phi(v)$, a nonzero real number, so the quotient and remainder are uniquely determined in $S[t]$. Define $\Quot_v(f)$ by evaluating the quotient at $t=0$:
\begin{equation}\label{eq:Q}
 \Quot_v(f)(x)=q(x,0).
\end{equation}
For example, when the input is $Q_\Phi f$, the division is exact and the quotient is $f(x+tv)$. Thus the first of the following identities is immediate:
\begin{equation}\label{eq:Q-properties}
 \Quot_v(Q_\Phi f)=f,\qquad \Quot_v(S_r)\subseteq S_{r-n}.
\end{equation}
The second property follows by total homogeneity in $(x,t)$ (equivalently, each coefficient of $t^j$ in the quotient has degree $r-n-j$ if nonzero).

\begin{definition}\label{def:L}
The polynomial realization of \eqref{eq:E} is
\begin{equation}\label{eq:L}
 \LL_{m,v} f(x)=\frac{1}{2\kappa}\Quot_v\!\left(\sum_{\tau\in\Omega}C_{m,\tau}(x)(f(x+\tau)-f(x))\right).
\end{equation}
\end{definition}
For the fixed regular vector $v$ we abbreviate $\LL_{m,v}$ to $\LL_m$. This is a real linear operator on $S$, acting componentwise on vectors. It agrees with $\EE_m$ whenever the latter has polynomial output, since $\Quot_v(Q_\Phi f)=f$. In particular, Lemma~\ref{lem:preserve} implies that $\LL_m$ preserves $\MM_m$ and that $\LL_mF=\EE_mF$ on this space. On general inputs $\LL_m$ may depend on $v$ and need not be $W$-equivariant. We shall see in Section~\ref{sec:catalan} that the final lift is nevertheless independent of this choice.

It remains to verify the other requirement of Section~\ref{sec:euler}: that $\LL_m$ is Euler-type. This involves two properties, the action on the highest homogeneous part and preservation of parity.

\Needspace{5\baselineskip}
\begin{lemma}\label{lem:leading}
The operator $\LL_m$ is Euler-type in the sense of Definition~\ref{def:euler-type}.
\end{lemma}
\begin{proof}
Let $f\in S_r$. First consider its highest homogeneous part. By \eqref{eq:C} the degree $n+1$ component of $C_{m,\tau}$ is $Q_\Phi(x)\tau(x)$, and the degree $r-1$ component of $f(x+\tau)-f(x)$ is $\partial_\tau f(x)$. Therefore the numerator sum in \eqref{eq:L} has degree at most $n+r$, with top part
\[
 Q_\Phi\sum_{\tau\in\Omega}\tau(x)\partial_\tau f
 =2\kappa rQ_\Phi f
\]
by \eqref{eq:roots}; the case $r=0$ is immediate. Hence \eqref{eq:Q-properties} gives $[\LL_m f]_r=rf$ and $\deg\LL_m f\leq r$.

For parity, \eqref{eq:C} gives $C_{m,-\tau}(-x)=(-1)^n C_{m,\tau}(x)$. Replacing $x$ by $-x$ and then changing $\tau$ to $-\tau$ in the sum shows that the numerator in \eqref{eq:L} has parity $(-1)^{n+r}$. Since $\Quot_v$ lowers homogeneous degrees by $n$, $\LL_m f$ has parity $(-1)^r$. The degree bound, leading component and parity together give \eqref{eq:euler-type}.
\end{proof}

\section{Bases for extended Catalan arrangements}\label{sec:catalan}
The preceding section gives an Euler-type operator that preserves the space of affine Catalan logarithmic vectors. We now use it to compute lifts of homogeneous vectors. Ziegler restriction provides the existence of a lift, the spectral projection determines its lower-degree terms, and the same restriction map verifies that the lifted vectors form a basis. This approach uses only the known freeness of the Catalan cone, not any explicit basis of the cone itself.

\subsection{Restriction and lifting}
For a multiarrangement $(\mathcal A,\mu)$, write $D(\mathcal A,\mu)$ for the derivations of its polynomial ring taking each defining form $\alpha$ into the ideal $(\alpha^{\mu(H_\alpha)})$. The Ziegler restriction of a central arrangement $\mathcal C$ containing $z=0$ is the multiarrangement $(\mathcal A,\mu)$ in $z=0$ obtained by restricting the other hyperplanes and counting coincidences with multiplicity. The graded map
\[
 \operatorname{res}:D_0(\mathcal C)\longrightarrow D(\mathcal A,\mu),
 \qquad \theta_F\longmapsto\theta_{F(x,0)}
\]
is well-defined: the product of the distinct defining forms with a given restriction divides the corresponding normal component. Geometrically, the map records the coefficients on the hyperplane at infinity. For a homogeneous coefficient vector $F(x,z)$ of degree $r$, the restriction $F(x,0)$ is precisely the degree $r$ component of $F(x,1)$. Thus the inverse problem for restriction is a lifting problem for highest homogeneous parts.

The following elementary observation will allow us to verify both the Catalan and the Shi bases after computing their restrictions.

\begin{lemma}\label{lem:basis-restriction}
The kernel of $\operatorname{res}$ is $zD_0(\mathcal C)$. If homogeneous $\theta_1,\ldots,\theta_\ell\in D_0(\mathcal C)$ restrict to an $S$-basis of $D(\mathcal A,\mu)$, then they form an $R$-basis of $D_0(\mathcal C)$.
\end{lemma}
\begin{proof}
If a coefficient vector vanishes at $z=0$, it is divisible by $z$. Division by $z$ preserves each logarithmic condition because all defining forms other than $z$ are relatively prime to $z$. This proves the kernel assertion.

To prove generation, let $\theta\in D_0(\mathcal C)$ be homogeneous of degree $r$. Express its restriction in the restricted basis with homogeneous coefficients $g_i\in S$, of degrees $r-\deg\theta_i$ when nonzero. Then $\operatorname{res}(\theta-\sum_i g_i\theta_i)=0$, so
\[
 \theta=\sum_i g_i\theta_i+z\eta,
 \qquad \eta\in D_0(\mathcal C),\quad \deg\eta=r-1\text{ if }\eta\ne0.
\]
Induction on degree shows that $\eta$, and therefore $\theta$, lies in the span of the $\theta_i$. For independence, suppose that there is a nonzero relation over $R$. Cancel the largest common power of $z$ from its coefficients, and then restrict to $z=0$. This gives a nonzero relation over $S$ among the restricted basis elements, a contradiction.
\end{proof}

For the Catalan cone the restricted multiplicity is constant $2m+1$. Let
\[
 \HH_m=\{F\in S^\ell\mid F(wx)=wF(x),\ \alpha(F)\in\alpha(x)^{2m+1}S
 \text{ for all }w\in W,\ \alpha\in\Phi^+\}.
\]
This is the graded space of $W$-invariant derivations of the Coxeter multiarrangement. We need a preimage of any homogeneous vector in this space which is also equivariant and of the same parity. The existence of an arbitrary preimage follows from freeness; the symmetry conditions can be imposed by averaging.

\begin{lemma}\label{lem:lift}
For every homogeneous $F\in\HH_m$ of degree $r$, there exists $K\in\MM_m$ with $[K]_r=F$, degree at most $r$, and parity $(-1)^r$.
\end{lemma}
\begin{proof}
Known Catalan freeness \cite{Yoshinaga} and Ziegler's restriction theorem \cite{Ziegler} give surjectivity of the graded map onto $D(\mathcal A_\Phi,2m+1)$. Take a homogeneous preimage $\theta_H$ of $\theta_F$ of degree $r$ and put $K_0(x)=H(x,1)$. This has highest part $F$ and satisfies the affine Catalan logarithmic conditions.

Since the Catalan arrangement is invariant under $W$ and $x\mapsto -x$, the vectors
\[
 K_1(x)=\frac1{|W|}\sum_{w\in W}w^{-1}K_0(wx),\qquad
 K(x)=\frac{K_1(x)+(-1)^r K_1(-x)}2
\]
also satisfy these conditions. Equivariance and homogeneity of $F$ ensure that both averages preserve its highest part. The vector $K$ is $W$-equivariant and has parity $(-1)^r$, as required.
\end{proof}

\begin{theorem}\label{thm:lift}
For any homogeneous $F\in\HH_m$ of degree $r$, define
\begin{equation}\label{eq:liftformula}
 \mathcal U_m(F)=\pi_r(\LL_m)F
 =\frac{1}{2^s s!}\prod_{k=1}^{s}\bigl(\LL_m-(r-2k)\Id\bigr)F,
 \qquad s=\lfloor r/2\rfloor.
\end{equation}
Then $G=\mathcal U_m(F)$ is the unique element of $\MM_m$ of degree at most $r$ with $[G]_r=F$ and $\EE_mG=rG$. It is independent of the auxiliary regular vector $v$. Extending $\mathcal U_m$ linearly on homogeneous summands gives a filtered real vector-space isomorphism $\HH_m\to\MM_m$, intertwining $E$ and $\EE_m$.
\end{theorem}
\begin{proof}
Choose $K$ as in Lemma~\ref{lem:lift}. By Lemmas~\ref{lem:preserve} and \ref{lem:leading} and the definition of $\LL_m$, this operator preserves $\MM_m$ and is Euler-type. The difference $K-F$ has degree at most $r-2$ and parity $(-1)^r$, so it is annihilated by $\pi_r(\LL_m)$. Thus \eqref{eq:general-lift} gives
\[
 G=\pi_r(\LL_m)F=\pi_r(\LL_m)K\in\MM_m.
\]
The right-hand side belongs to $\MM_m$ by preservation; the left-hand side is computed entirely from the given homogeneous vector $F$. In particular, although the existence of $K$ is needed for the proof, none of its coefficients are needed for the construction.

Proposition~\ref{prop:projection} gives the highest part and uniqueness of the eigenvector. Since $\LL_m=\EE_m$ on $\MM_m$, the eigenvalue equation is independent of $v$, and so is $G$.

The map $\mathcal U_m$ preserves highest homogeneous parts. Conversely, the highest part of any vector in $\MM_m$ belongs to $\HH_m$ by the divisibility conditions. Subtracting its lift and inducting on degree proves surjectivity; preservation of highest parts gives injectivity. The eigenvalue equation gives the intertwining relation. This is a filtered vector-space isomorphism, not an assertion of $S^W$-linearity.
\end{proof}

\subsection{A basis formula from primitive derivations}
Theorem~\ref{thm:lift} applies to any equivariant homogeneous logarithmic vector of odd multiplicity. To obtain a basis, we use the homogeneous basis constructed by Terao via the primitive derivation. We recall its formula to make the input to the lifting procedure explicit.

Let $P_1,\ldots,P_\ell$ be homogeneous basic invariants of $S^W$ with $\deg P_i=e_i+1$ and $\deg P_\ell=h$. Define the primitive derivation $D$ on the fraction field of $S$ by $D(P_i)=\delta_{i\ell}$; it is $W$-invariant. For a vector of rational functions $f=(f_1,\ldots,f_\ell)^{\mathsf T}$ put
\[
 J(f)=\left(\frac{\partial f_j}{\partial x_i}\right)_{1\leq i,j\leq\ell}.
\]
By Terao's theorem \cite[Theorem 1.1]{Terao}, the columns
\begin{equation}\label{eq:terao}
 F_i=J(D^m x)^{-1}\nabla P_i,\qquad d_i=mh+e_i\quad(1\leq i\leq\ell)
\end{equation}
are polynomial vectors and their derivations form a homogeneous $S$-basis of $D(\mathcal A_\Phi,2m+1)$. Here $D^m$ acts componentwise, $D^0x=x$, and the basic invariants need not be flat. The orthonormal-coordinate convention is important for the displayed Jacobian formula. We fix the basic invariants throughout; changing their choice can change the homogeneous inputs $F_i$ and hence the lifted basis. This dependence is distinct from the independence of the auxiliary vector $v$ for a fixed input.

Moreover $F_i\in\HH_m$. Indeed, $D^m x$ is equivariant since $D$ is $W$-invariant. For an equivariant rational vector $f$, differentiating $f(wx)=wf(x)$ gives $J(f)(wx)=wJ(f)(x)w^{-1}$ with our Jacobian convention, using orthogonality. The gradient of $P_i$ is equivariant, so the product in \eqref{eq:terao} is equivariant as well.

\begin{theorem}\label{thm:main}
For $1\leq i\leq\ell$, let $F_i,d_i$ be given by \eqref{eq:terao} and put $q_i=\lfloor d_i/2\rfloor$. Define
\begin{equation}\label{eq:main}
 G_i=\frac{1}{2^{q_i}q_i!}\prod_{k=1}^{q_i}\bigl(\LL_m-(d_i-2k)\Id\bigr)F_i.
\end{equation}
Then $G_i\in\MM_m$, $\EE_m G_i=d_iG_i$, and $[G_i]_{d_i}=F_i$. The vector $G_i$ is independent of the choice of $v$. The derivations
\begin{equation}\label{eq:catbasis}
 \Theta_i=z^{d_i}\sum_{j=1}^{\ell}(G_i)_j(x/z)\partial_{x_j}\qquad(1\leq i\leq\ell),
\end{equation}
together with $\theta_E$, form an $R$-basis of $D(\mathbf c\Cat^m(\Phi))$.
\end{theorem}
\begin{proof}
All assertions about $G_i$ follow from Theorem~\ref{thm:lift}.
For every $\alpha\in\Phi^+$, write $\alpha(G_i)=p_m(\alpha(x))q$ with $q\in S$. If $q\ne0$, its degree is at most $d_i-(2m+1)$. Homogenization gives
\[
 \Theta_i(\alpha(x)-jz)=
 \prod_{k=-m}^{m}(\alpha(x)-kz)\,z^{d_i-(2m+1)}q(x/z),
\]
with the right side taken as zero if $q=0$. Thus $\Theta_i\in D_0(\mathbf c\Cat^m(\Phi))$. Their restrictions are Terao's basis $\theta_{F_i}$ by \eqref{eq:terao}. Lemma~\ref{lem:basis-restriction} and \eqref{eq:decomposition} give the basis assertion.
\end{proof}

\begin{corollary}\label{cor:arb}
The same construction works for any homogeneous $S$-basis of $D(\mathcal A_\Phi,2m+1)$ whose coefficient vectors are $W$-equivariant: apply $\mathcal U_m$ to each column and homogenize in its degree.
\end{corollary}
\begin{proof}
Apply Theorem~\ref{thm:lift} and Lemma~\ref{lem:basis-restriction} to the chosen basis.
\end{proof}

\begin{remark}[Descending-degree computation]\label{rem:recursion}
For homogeneous $f\in S_q$, write $L_{m,j}f=[\LL_m f]_{q-2j}$ for $j\geq1$, and extend linearly, including to vectors. Thus $\LL_m=E+\sum_{j\geq1}L_{m,j}$, with each $L_{m,j}$ lowering degree by $2j$. If $G=\sum_{k=0}^s G^{[k]}$ with $G^{[k]}\in S_{r-2k}^\ell$, the equation $\LL_mG=rG$ gives
\begin{equation}\label{eq:recursion}
 G^{[0]}=F,\qquad
 G^{[k]}=\frac{1}{2k}\sum_{j=1}^{k} L_{m,j}G^{[k-j]}
 \quad(1\leq k\leq s).
\end{equation}
Comparing parts of degree $r-2k$ proves the recursion. Polynomial division in \eqref{eq:Q} computes its terms without solving for unknown affine logarithmic coefficients. The formula does not assert better computational complexity than type-specific constructions.
\end{remark}

\Needspace{12\baselineskip}
\section{Bases for extended Shi arrangements}\label{sec:shi}
Throughout this section $m\geq1$. We now turn to the second step of the construction: passing from the least-degree Catalan element to a basis of the Shi cone. Unlike the Catalan construction, this step uses a single coefficient vector and does not require any further spectral projection.

\subsection{The desired restrictions}\label{subsec:shi-target}
Let $U(x,z)=z^{mh+1}G_1(x/z)$ be the coefficient vector of the least-degree Catalan element $\Theta_1$ given by Theorem~\ref{thm:main}. It satisfies $U(x,0)=F_1(x)$ and $U(wx,z)=wU(x,z)$. The Ziegler restriction of the Shi cone is $(\mathcal A_\Phi,2m)$, whose module has an $S$-basis of degree $mh$ by Terao \cite{Terao}. Thus its degree $mh$ part has dimension $\ell$, and its lower-degree parts vanish.

We first identify the homogeneous vectors that we wish to lift. For $u\in V$, put
\begin{equation}\label{eq:shi-target}
 f_u=\partial_uF_1.
\end{equation}
The degree of $f_u$ is $mh$ whenever it is nonzero. Since $F_1$ satisfies the logarithmic conditions of multiplicity $2m+1$, write $\alpha(F_1)=\alpha(x)^{2m+1}q_\alpha(x)$ for each $\alpha\in\Phi^+$. Differentiation gives
\[
 \alpha(f_u)=(2m+1)\alpha(x)^{2m}\alpha(u)q_\alpha(x)
              +\alpha(x)^{2m+1}\partial_u q_\alpha(x).
\]
Consequently $\theta_{f_u}\in D(\mathcal A_\Phi,2m)$. The linear map $u\mapsto f_u$ is $W$-equivariant: differentiating $F_1(wx)=wF_1(x)$ gives
\[
 w f_u(w^{-1}x)=f_{wu}(x).
\]
Its kernel is $W$-invariant and proper, since $F_1$ is nonconstant. By irreducibility of $V$, the kernel is zero. Since the target degree $mh$ space has dimension $\ell$, the map
\begin{equation}\label{eq:shi-isom}
 V\longrightarrow D(\mathcal A_\Phi,2m)_{mh},\qquad u\longmapsto\theta_{f_u}
\end{equation}
is a $W$-isomorphism. In particular the vectors $f_{\alpha_i}$, for the simple roots $\alpha_i$, give a basis in this degree and their derivations form an $S$-basis of the even multiarrangement module.

By the kernel assertion of Lemma~\ref{lem:basis-restriction}, any nonzero homogeneous Shi $D_0$-element can be divided by its maximal power of $z$ to obtain a nonzero restriction. The vanishing of the lower-degree parts of the even multiarrangement module therefore implies that the Shi $D_0$-module has no nonzero element of degree less than $mh$. Restriction is consequently injective in degree $mh$. This does not require Shi freeness.

Our goal is thus to construct homogeneous Shi logarithmic vectors $B_i$ of degree $mh$ with $B_i(x,0)=f_{\alpha_i}(x)$. Such vectors, if constructed, are uniquely determined and form a basis by Lemma~\ref{lem:basis-restriction}. They also have the restrictions prescribed for SRB$-$ by the isomorphism \eqref{eq:shi-isom}. We proceed in two stages. First, a corrected affine reflection constructs a vector with restriction $f_\beta$, where $\beta$ is the highest root. Second, corrected simple reflections change the direction of this derivative to each simple root.

\subsection{Operators associated with reflections}
Let $\alpha_1,\ldots,\alpha_\ell$ be the simple roots and $\beta$ the highest root. For a root $\alpha$, put $\alpha^\vee=2\alpha/\ip{\alpha}{\alpha}$; since the highest root is long, $\beta^\vee=\beta$.

The reason for using the highest root is that the affine reflection in $\beta(x)=z$ differs from the finite reflection $s_\beta$ by translation by $z\beta$. On the equivariant vector $U$, the induced difference will therefore yield $f_\beta$ upon division by $z$ and restriction. However, neither this affine reflection nor a simple reflection preserves the entire Shi arrangement. We show that each fails on exactly one hyperplane, and that a single correction factor suffices to restore the logarithmic conditions.

To treat both types of reflections uniformly, set
\[
 a_0=z-\beta(x),\quad \nu_0=-\beta,\qquad
 a_i=\alpha_i(x),\quad \nu_i=\alpha_i\quad(1\leq i\leq\ell).
\]
For $0\leq i\leq\ell$ define
\begin{equation}\label{eq:reflections}
 r_i(x,z)=(x-a_i\nu_i^\vee,z),\qquad
 \rho_iF=s_{\nu_i}(F\circ r_i).
\end{equation}
Here $s_\nu$ is the orthogonal reflection of $V$ in $\nu(x)=0$. Each $r_i$ fixes $z$ and the hyperplane $a_i=0$ pointwise, with $a_i\circ r_i=-a_i$. For $i=0$ this is $(s_\beta x+z\beta,z)$; for $i\geq1$ it is $(s_{\alpha_i}x,z)$. The action $\rho_i$ is the induced action on derivations annihilating $z$.

\Needspace{9\baselineskip}
\begin{lemma}\label{lem:shi-hyperplanes}
For each $0\leq i\leq\ell$, the hyperplanes $a_i=0$ and $a_i=mz$ belong to $\mathbf c\Shi^m(\Phi)$. The map $r_i$ permutes the hyperplanes of $\mathbf c\Shi^m(\Phi)$ other than $a_i=mz$, which is sent to $a_i=-mz$ outside the arrangement.
\end{lemma}
\begin{proof}
For $i\geq1$, the reflection $s_{\alpha_i}$ permutes $\Phi^+\setminus\{\alpha_i\}$. For the root $\alpha_i$, it sends $\alpha_i(x)=jz$ to $\alpha_i(x)=-jz$. The interval $1-m,\ldots,m-1$ is symmetric about zero, and the sole exception is $j=m$.

For $i=0$, take $\alpha\in\Phi^+$ and put $c=\ip{\alpha}{\beta}$. The highest root is dominant: if $\ip{\alpha_j}{\beta}<0$ for a simple root, $s_{\alpha_j}\beta$ would be greater than $\beta$. Thus $c\geq0$. By \eqref{eq:roots}, $c\in\{0,1,2\}$ and $c=2$ only when $\alpha=\beta$. Writing $(x',z)=r_0(x,z)$, we have $\alpha(x')=\alpha(x)-c\beta(x)+cz$. For $c=0$ the hyperplane is fixed. For $c=1$, the root $\beta-\alpha=-s_\beta\alpha$ is positive, since $\beta$ is highest and $\alpha\ne\beta$. The hyperplane $\alpha(x)=jz$ maps to $(\beta-\alpha)(x')=(1-j)z$; the endpoints $1-m$ and $m$ are interchanged by $j\mapsto1-j$. For $c=2$, $\alpha=\beta$ and $\beta(x')=(2-j)z$. The interval $2-m,\ldots,m$ is invariant under this transformation, while $j=1-m$ maps to $m+1$. The exceptional hyperplane is $\beta(x)=(1-m)z$, namely $a_0=mz$. Also $a_0=0$ is $\beta(x)=z$, which belongs to the Shi arrangement since $m\geq1$. In every case $z=0$ is fixed.
\end{proof}

For $0\leq i\leq\ell$ define the rational operator
\begin{equation}\label{eq:shioperator}
 A_iF=\frac{a_i-mz}{a_i}(F-\rho_iF).
\end{equation}
The numerator $F-\rho_iF$ measures the change under reflection. On every hyperplane except the one sent outside the arrangement, the reflected vector satisfies the required logarithmic condition. The factor $a_i-mz$ repairs this exceptional hyperplane by forcing the entire vector to vanish there. Dividing by $a_i$ keeps the operator of degree zero, but requires a separate check of polynomiality and of tangency on the reflecting hyperplane itself. The following lemma carries out these checks on the full $D_0$-module for all $i$ at once.
\begin{lemma}\label{lem:shi-preserve}
The operator $A_i$ maps $D_0(\mathbf c\Shi^m(\Phi))$ into itself, identifying derivations with their coefficient vectors. It preserves the degree of homogeneous elements whenever their images are nonzero. In addition, every coefficient of $A_iF$ is divisible by $a_i-mz$.
\end{lemma}
\begin{proof}
Let $F\in D_0(\mathbf c\Shi^m(\Phi))$ and put $N=F-\rho_iF$. Write $s=s_{\nu_i}$ and $\nu=\nu_i$, so $\rho_iF=s(F\circ r_i)$.

\smallskip
\noindent\emph{(1) Polynomiality.} On $a_i=0$ the point $(x,z)$ is fixed by $r_i$. Since $F$ is tangent to that hyperplane and has zero $\partial_z$ coefficient, $\nu(F)$ vanishes there. Hence $sF=F$ there and $\rho_iF=F$. Every component of $N$ is divisible by $a_i$, so $A_iF$ is polynomial with all components divisible by $a_i-mz$.

\smallskip
\noindent\emph{(2) The reflecting hyperplane.} Dividing by $a_i$ could remove the required normal factor. Write $f=\nu(F)=a_i g$ with $g\in R$. As $s\nu=-\nu$ and $a_i\circ r_i=-a_i$,
\[
 \nu(N)=f+f\circ r_i=a_i(g-g\circ r_i).
\]
The difference $g-g\circ r_i$ vanishes on the fixed hyperplane $a_i=0$, so $a_i^2$ divides $\nu(N)$. The normal component of $A_iF$ retains the factor $a_i$ after division.

\smallskip
\noindent\emph{(3) The exceptional hyperplane.} At $a_i=mz$, every coefficient of $A_iF$ vanishes by (1), regardless of the value of $\rho_iF$.

\smallskip
\noindent\emph{(4) All other hyperplanes.} Let $H$ be a defining hyperplane distinct from $a_i=0$, $a_i=mz$ and $z=0$. By Lemma~\ref{lem:shi-hyperplanes}, $r_iH$ belongs to the arrangement. At a point of $H$, $F\circ r_i$ is tangent to $r_iH$. Applying the linear reflection shows that $\rho_iF$ is tangent to $H$ (the derivative on the $V$-directions with zero $z$-component is $s$). Thus $N$ is tangent to $H$. Its defining form is relatively prime to $a_i$, so the division in \eqref{eq:shioperator} preserves the condition. The $z=0$ condition is automatic. The operators are homogeneous of degree zero since $r_i$ is linear on $V\oplus\R$ and the correcting factor is a ratio of linear forms. This proves the lemma.
\end{proof}

\subsection{The initial Shi derivation}
We apply the corrected affine reflection to the vector $U$ introduced in Section~\ref{subsec:shi-target}. Since $U$ is equivariant, its difference under the affine reflection can be written as an ordinary translation difference. This vanishes at $z=0$; dividing by $z$ gives the desired directional derivative on restriction. More precisely, put
\begin{equation}\label{eq:shiseed}
 B_0=\frac{1}{z}A_0U
 =\frac{\beta(x)+(m-1)z}{\beta(x)-z}
   \frac{U(x,z)-U(x-z\beta,z)}{z}.
\end{equation}
Indeed, $s_\beta(x-z\beta)=s_\beta x+z\beta$, so equivariance gives $\rho_0U(x,z)=U(x-z\beta,z)$. The displayed expression is initially interpreted in the fraction field. Its polynomiality follows from the next lemma.
\begin{lemma}\label{lem:shi-seed}
The vector $B_0$ belongs to $D_0(\mathbf c\Shi^m(\Phi))$, is homogeneous of degree $mh$, and satisfies
\[
 B_0(x,0)=\partial_\beta F_1(x)\ne0.
\]
\end{lemma}
\begin{proof}
The inclusion $\Shi^m(\Phi)\subset\Cat^m(\Phi)$ implies $U\in D_0(\mathbf c\Shi^m(\Phi))$. Lemma~\ref{lem:shi-preserve} implies $A_0U$ is polynomial and belongs to the same module. The difference $U(x,z)-U(x-z\beta,z)$ vanishes at $z=0$, and $a_0$ is relatively prime to $z$. Thus $A_0U$ is divisible by $z$. Dividing by $z$ preserves the logarithmic conditions for every defining form $\alpha(x)-jz$, since these forms are relatively prime to $z$. Hence $B_0$ is a polynomial logarithmic vector of degree $mh$ if nonzero.

Taylor expansion in the $x$-variables gives
\[
 U(x-z\beta,z)=U(x,z)-z\partial_\beta U(x,z)+\tfrac{z^2}{2!}\partial_\beta^2U(x,z)-\cdots.
\]
Consequently, after multiplying \eqref{eq:shiseed} by $\beta(x)-z$ and setting $z=0$, we get $\beta(x)B_0(x,0)=\beta(x)\partial_\beta F_1(x)$. Canceling $\beta(x)$ gives the restriction formula.

Since the map \eqref{eq:shi-isom} is injective and $\beta\ne0$, the restriction $f_\beta$ is nonzero.
\end{proof}

\subsection{Propagation to the simple roots}
The preceding lemma gives the lift of the derivative in the direction of the highest root. To construct the remaining vectors, observe how the operator $A_i$ changes the direction of a derivative on restriction. If a Shi logarithmic vector $F$ restricts to $f_u$, then for $i\geq1$, multiplying \eqref{eq:shioperator} by $\alpha_i(x)$ and setting $z=0$ gives
\begin{equation}\label{eq:propagation}
 (A_iF)(x,0)=f_u(x)-s_{\alpha_i}f_u(s_{\alpha_i}x)
 =f_{u-s_{\alpha_i}u}(x)=\ip{\alpha_i^\vee}{u}f_{\alpha_i}(x).
\end{equation}
We used the equivariance of the map $u\mapsto f_u$ in \eqref{eq:shi-isom}. Thus $A_i$ sends a lift of $f_u$ to a lift of a scalar multiple of $f_{\alpha_i}$. When that scalar is nonzero, we divide by it to obtain the prescribed normalization.

Choose a vertex $i_1$ with $\ip{\alpha_{i_1}^\vee}{\beta}\ne0$; one exists because the simple roots span $V$. Then $B_{i_1}=A_{i_1}B_0/\ip{\alpha_{i_1}^\vee}{\beta}$ has restriction $f_{\alpha_{i_1}}$. Once a vector $B_i$ with restriction $f_{\alpha_i}$ has been obtained, an adjacent vertex $j$ can be reached by
\begin{equation}\label{eq:shi-recursion}
 B_j=\frac{A_j B_i}{\ip{\alpha_j^\vee}{\alpha_i}}.
\end{equation}
The denominator is nonzero for adjacent vertices. The connectedness of the Dynkin diagram means that every simple root is reached from $i_1$. In closed form, for each $i$ choose a path $i_1,\ldots,i_t=i$ in this diagram and define
\begin{equation}\label{eq:path}
 B_i=\frac{A_{i_t}\cdots A_{i_1}B_0}
 {\ip{\alpha_{i_1}^\vee}{\beta}\prod_{k=2}^{t}\ip{\alpha_{i_k}^\vee}{\alpha_{i_{k-1}}}}.
\end{equation}
All denominators are nonzero. The operators act from right to left.

\Needspace{9\baselineskip}
\begin{theorem}\label{thm:shi}
The vectors $B_1,\ldots,B_\ell$ defined by \eqref{eq:shiseed} and \eqref{eq:path} are homogeneous polynomial vectors of degree $mh$ and independent of the choices of paths and starting vertex. Put $\psi_i=\theta_{B_i}$. Then $\theta_E,\psi_1,\ldots,\psi_\ell$ form an $R$-basis of $D(\mathbf c\Shi^m(\Phi))$. Moreover,
\begin{equation}\label{eq:srb-minus}
 \psi_i\in(\alpha_i(x)-mz)\Der_{\R}(R),\qquad
 B_i(x,0)=\partial_{\alpha_i}F_1(x).
\end{equation}
\end{theorem}
\begin{proof}
Lemmas~\ref{lem:shi-preserve} and \ref{lem:shi-seed} and repeated application of \eqref{eq:propagation} give homogeneous Shi logarithmic vectors of degree $mh$ with the asserted restrictions. Divisibility follows from the last operator $A_i$. Restriction is injective in this degree, so the choices do not affect the result.

By \eqref{eq:shi-isom}, the restrictions $\theta_{f_{\alpha_i}}$ form an $S$-basis of the even multiarrangement module. Lemma~\ref{lem:basis-restriction} and \eqref{eq:decomposition} therefore prove the basis assertion.
\end{proof}

\subsection{Relation with the simple-root bases}
The basis constructed in Theorem~\ref{thm:shi} corresponds to the simple roots under the restriction isomorphism. To obtain the other simple-root basis, it suffices to replace the simple roots by their dual basis in $V$. This is a constant change of basis, independent of $x$ and $z$. Let $M=(\ip{\alpha_i}{\alpha_j})_{1\leq i,j\leq\ell}$ be the Gram matrix of the simple roots, and define
\begin{equation}\label{eq:srb-plus}
 [\varphi_1,\ldots,\varphi_\ell]=[\psi_1,\ldots,\psi_\ell]M^{-1}.
\end{equation}
\begin{proposition}\label{prop:srb}
The bases $\psi_1,\ldots,\psi_\ell$ and $\varphi_1,\ldots,\varphi_\ell$ are SRB$-$ and SRB$+$, respectively, in the sense of \cite{AT}, with the $W$-isomorphism $u\mapsto f_u$ as normalization. In particular, for $j\ne i$,
\[
 \varphi_i(\alpha_j(x)+mz)\in(\alpha_j(x)+mz)R.
\]
\end{proposition}
\begin{proof}
By \eqref{eq:shi-isom}, $u\mapsto\theta_{f_u}$ is a $W$-isomorphism onto the degree $mh$ part of the even multiarrangement module, and Theorem~\ref{thm:shi} shows that restriction in that degree is an isomorphism. In the definition of the simple-root bases (Definition 1.2 of the preprint version \cite{AT}), choose this $W$-isomorphism. The unique inverse images of the simple roots under the resulting identification are the $\psi_i$, by \eqref{eq:srb-minus}; the unique inverse images of the dual basis are the $\varphi_i$, by \eqref{eq:srb-plus}. They are therefore SRB$-$ and SRB$+$, respectively. Other choices of the $W$-isomorphism change both bases by a common nonzero scalar, since $V$ is an absolutely irreducible reflection representation. The asserted divisibility is Theorem 1.3(1) of the preprint version of \cite{AT}.
\end{proof}

\begin{remark}[Relation with the $m$-Euler derivation]\label{rem:m-euler}
The least-degree Catalan derivation $\Theta_1$ is an $m$-Euler derivation in the sense of \cite[Definition 4.1, preprint version]{AT}. Their Theorem 4.3 gives an $m$-Euler derivation from SRB$+$. With the normalization of Proposition~\ref{prop:srb}, the identity is
\begin{equation}\label{eq:m-euler}
 \sum_{i=1}^{\ell}(\alpha_i(x)+mz)\varphi_i=(mh+1)\Theta_1.
\end{equation}
Indeed, the left side is in the degree $mh+1$ part of $D_0(\mathbf c\Cat^m(\Phi))$ by that theorem. Writing $\omega_1^\vee,\ldots,\omega_\ell^\vee$ for the fundamental coweights, with $\ip{\alpha_j}{\omega_i^\vee}=\delta_{ij}$, the Ziegler restriction of its coefficient vector is
\[
 \sum_{i=1}^{\ell}\alpha_i(x)\partial_{\omega_i^\vee}F_1(x)
 =\sum_{j=1}^{\ell}x_j\partial_{x_j}F_1(x)=(mh+1)F_1(x).
\]
Here we used $x=\sum_i\alpha_i(x)\omega_i^\vee$ and Euler's identity. The degree $mh+1$ Catalan $D_0$-space is one-dimensional by Theorem~\ref{thm:main}; its restriction is nonzero since $F_1\ne0$. This proves \eqref{eq:m-euler}. Thus the construction in this paper goes in the opposite direction to the known formula: starting with an $m$-Euler derivation, we obtain SRB$-$ and SRB$+$ by corrected reflections.
\end{remark}

\begin{remark}[Relation with known reflection formulas]\label{rem:reflection-comparison}
Identifying vectors with derivations, \eqref{eq:propagation} and restriction injectivity give
\[
 A_i\psi_j=\ip{\alpha_i^\vee}{\alpha_j}\psi_i,
 \qquad A_i\varphi_j=\frac{2\delta_{ij}}{\ip{\alpha_i}{\alpha_i}}\psi_i.
\]
These identities also follow from Abe and Terao's formulas \cite[Theorem 3.5(1) and Corollary 4.5, preprint version]{AT}. In type $B_\ell$, Wang constructs a Shi basis starting from Kawanoue's Catalan basis \cite{WangB,Kawanoue}. In our notation the complementary finite reflection operator has the form
\[
 2\Id-A_i=\frac{\alpha_i(x)+mz}{\alpha_i(x)}\Id
 -\frac{mz-\alpha_i(x)}{\alpha_i(x)}\rho_i.
\]
Thus the finite simple-reflection step is shared with previous constructions; the corrected highest-root seed \eqref{eq:shiseed} works without a minuscule coweight. Since the least-degree Catalan $D_0$-space is one-dimensional, any nonzero column in that degree gives the same simple-root bases up to an overall scalar. In particular the Shi transfer can be used independently of the Euler lift.
\end{remark}

\Needspace{8\baselineskip}
\section*{AI-use disclosure}
The main basis constructions were developed through extensive interaction with generative AI (ChatGPT, OpenAI). The author formulated the research problem and guided the exploration. Generative AI was also used in developing mathematical arguments, checking examples symbolically, and preparing and revising the manuscript. The author is responsible for the critical evaluation of the arguments and the mathematical content of the final manuscript.

\end{document}